\documentclass[12pt]{amsart}

\usepackage[a4paper, inner=3.25cm,outer=3.25cm, top=2.5cm, bottom=2.5cm]{geometry}

\usepackage{amsmath, amsfonts, amssymb, amsthm, mathrsfs}

\usepackage[utf8,utf8x]{inputenc}
\usepackage[pagebackref=true]{hyperref}
\hypersetup{%
	pdftitle = {},
	pdfkeywords = {},
	pdfsubject = {},
	pdfauthor = {},
	colorlinks = true,
	linktoc = page,
	citecolor = purple,
	linkcolor = blue 
}

\usepackage{xcolor}
\usepackage{caption}
\usepackage{tikz}
\usetikzlibrary{calc}
\usetikzlibrary{intersections}
\usetikzlibrary{cd}
\usetikzlibrary{patterns}

\tikzcdset{scale cd/.style={every label/.append style={scale=#1},
		cells={nodes={scale=#1}}}}

\usepackage{enumerate}
\usepackage{mfirstuc}

\usepackage{todonotes}

\newcommand{\CC }{\mathbb{C}}
\newcommand{\RR }{\mathbb{R}}

\newcommand{\ZZ }{\mathbb{Z}}

\newcommand{\Ac }{\mathcal{A}}

\newcommand{\Bc }{\mathcal{B}}

\newcommand{\Ic }{\mathcal{I}}

\newcommand{\Rc }{\mathcal{R}}
\newcommand{\Tc }{\mathcal{T}}

\newcommand{\isom }{\simeq}

\DeclareMathOperator{\Shi}{Shi}
\DeclareMathOperator{\Cat}{Cat}

\DeclareMathOperator{\im }{im}

\DeclareMathOperator{\sgn}{sgn}

\DeclareMathOperator{\rk}{rk}
\DeclareMathOperator{\codim}{codim}

\DeclareMathOperator{\h}{ht}

\numberwithin{equation}{section}

\theoremstyle{plain}
\newtheorem{lemma}[equation]{Lemma}
\newtheorem{theorem}[equation]{Theorem}

\newtheorem{conjecture}[equation]{Conjecture}

\newtheorem{corollary}[equation]{Corollary}
\newtheorem{proposition}[equation]{Proposition}
\theoremstyle{definition}
\newtheorem{definition}[equation]{Definition}
\newtheorem{remark}[equation]{Remark}

\newtheorem{example}[equation]{Example}
\newtheorem{problem}[equation]{Problem}

\newcommand{\epsi}{\varepsilon}
\DeclareMathOperator{\interior}{int}
\DeclareMathOperator{\cd}{cd}
\DeclareMathOperator{\wind}{wind}

\title[On restrictions of $K(\pi,1)$-arrangements]
{On restrictions of $K(\pi,1)$-arrangements}

\author{Paul M\"ucksch}
\address{Paul M\"ucksch,
	Institute for Algebra, Number Theory and Discrete Mathematics,
	Leibniz University Hannover,
	D-30169 Hannover, Germany}
\email{paul.muecksch+uni@gmail.com}

\begin{document}
	
\begin{abstract}
We study fundamental groups of complex hyperplane arrangements with respect to the restriction operation.
This yields a new test for the $K(\pi,1)$-property
which we apply to arrangements previously not known to be
aspherical or not. 
We show that there are complexified 
real (inductively) factored arrangements of rank at least $4$ which
are not $K(\pi,1)$-arrangements, settling a problem posed by Falk and Randell
and there are ideal subarrangements of Weyl arrangements
which are not aspherical, providing counterexamples to a conjecture by 
Amend and R\"ohrle. This in turn implies by a localization argument
that there are extended Shi and Catalan arrangements which are not $K(\pi,1)$.
Moreover, we show that another recent necessary condition due to Yoshinaga is preserved by restrictions.
The fact that all other known sufficient and necessary criteria for asphericity 
are preserved by restriction leads to the problem whether asphericity is actually hereditary
among arrangements.
\end{abstract}
	

\keywords{Hyperplane arrangements, Restriction of an arrangement, $K(\pi,1)$-arrangements.}
\subjclass[2020]{Primary: 52C35, 55P20, 32S22; Secondary: 14N20}

\maketitle


\section{Introduction}
\label{sec:Introduction}

Let $\Ac$ be an arrangement of hyperplanes in a complex vector space $V\cong\CC^\ell$,
i.e.\ a finite set of hyperplanes in $V$.
Denote by $M(\Ac) = V \setminus \cup_{H\in\Ac}H$ its complement, an open
complex manifold.
A fundamental problem is to understand when $M(\Ac)$ is a $K(\pi,1)$-space, that is, 
when all higher homotopy groups of $M(\Ac)$ vanish or equivalently when its universal covering space is contractible. 
We then say that $\Ac$ is a \emph{$K(\pi,1)$-arrangement} or that it is \emph{aspherical}. 
A consequence is torsion freeness of the fundamental group $G = \pi_1(M)$ and,
moreover, its cohomology has a nice description in terms of combinatorial data given by
the intersection lattice thanks to the Orlik-Solomon Theorem \cite{OrlSol1980_CombTop}.

The $K(\pi,1)$-problem, which asks for a characterization of such arrangements, is widely open.
Only a few sufficient and necessary criteria are known to decide
whether a given arrangement belongs to this class. 
On the one hand, the known instances of $K(\pi,1)$-arrangements are:
\begin{itemize}
	\item Complexified real \emph{simplicial} arrangements, thanks to Deligne \cite{Del72_SimplKpi1},
	
	\item \emph{Supersolvable} arrangements, or linearly fibered arrangements as shown by Terao \cite{Terao1986_ModEltsFibrations}, (see also \cite{FalkRandell1985_FiberTypeArrs}),
	
	\item \emph{Reflection arrangements} of complex reflection groups, due to Deligne \cite{Del72_SimplKpi1}, Orlik-Solomon \cite{OrSol82_UniReflArr}, and Bessis \cite{Bessis2015_Kpi1}
	and some of their restrictions thanks to Amend, Deligne and R\"ohrle \cite{ADR2020_Kpi1Restr},
	
	\item and complexified real rank $3$ \emph{factored} arrangements, 
	established by Paris \cite{Paris1995_FactoredRk3} (applying Falk's weight test \cite{Falk1995_Kpi1Arrs}).
\end{itemize}

On the other hand, effective methods to decide if a given arrangement
is not aspherical are few and far between. 
To the author's knowledge, they are all covered by one of the following methods:
\begin{itemize}
	\item to find a free abelian subgroup of $G$ whose rank is too high,
	a classical instance of which is the \emph{simple triangle test} for complexified
	real rank $3$ arrangements due to Falk and Randell \cite{FalkRandell87_HomotopyArr} 
	(see Subsection \ref{ssec:AbSubGs}),
	
	\item generic arrangements of rank $\geq 3$ are not aspherical by Hattori \cite{Hattori1975_generic},
		
	\item aspherical arrangements are \emph{formal}, thanks to Falk and Randell \cite{FalkRandell87_HomotopyArr},
	
	\item the \emph{consistency} method for real arrangements as shown by Yoshinaga \cite{Yoshinaga2024_Consistent} (see Theorem \ref{thm:YosKpiconsistent}),
	
	\item localization preserves asphericity due to Oka (see Lemma \ref{lem:Kpi1Local}),
	which, in turn, can be combined with the previous tests.
\end{itemize}

In this note we present a new necessary criterion which 
is derived from a useful relation between $G = \pi_1(M(\Ac))$ and the fundamental group 
$G^H := \pi_1(M(\Ac^H))$ of a restriction $\Ac^H$ to a hyperplane $H \in \Ac$ 
(see Lemma \ref{lem:RestDeconeMap} and Theorem \ref{thm:Kpi1RestrSubgroup}).
The key Lemma \ref{lem:RestDeconeMap} is similar to a construction used by Davis and Huang in 
\cite[Sec.~3.4]{DavisHuang2021_BordificationsHArrs} for Deligne groupoids of simplicial arrangements.
Our criterion is effective and we can resolve some problems.

Firstly, in \cite{Paris1995_FactoredRk3} Paris demonstrated that complexified
real factored arrangements of rank $3$ are aspherical using  Falk's weight
test \cite{Falk1995_Kpi1Arrs} which establishes a non-positive curvature
structure on a model of the universal covering space 
(for recent work employing related non-positive curvature structures in higher ranks see \cite{GoldmanHuang2026_AffineKpi1}). 
This led Falk and Randell in \cite[Problem~3.12]{FalkRandell2000_HomotopyTh2}
to ask if this extends to higher ranks.
Our first main theorem gives a negative answer.
\begin{theorem}[{Theorem \ref{thm:FactRk4NotKpi1}}]
	There are inductively factored real arrangements of rank at least $4$ which are not aspherical.
\end{theorem}

Next, we study the ideal subarrangements of Weyl arrangements introduced by Sommers and Tymoczko in \cite{SomTym2006_ExpBstableIdeals} (see Subsection \ref{ssec:WeylIdeal} for definitions). 
Their topology was investigated more closely by R\"ohrle in \cite{Roe17_Ideal} and
by Amend and R\"ohrle in \cite{AmendRoehrle2019_TopIdeal}. The authors state the following conjecture.
\begin{conjecture}[{\cite[Conj.~1.5]{AmendRoehrle2019_TopIdeal}}]
	\label{conj:AmenRoehrleIdealKpi1}
	Any ideal subarrangement of a Weyl arrangements is a $K(\pi,1)$-arrangement. 
\end{conjecture}

Our next theorem disproves the conjecture.
\begin{theorem}[{Theorem \ref{thm:IdealNotKpi1}}]
	\label{thm:IdealNonKpi1}
	There are ideal subarrangements of Weyl arrangements which are not aspherical.
\end{theorem}

A further consequence of our results is that they reveal errors in work by Amend and R\"ohrle \cite{AmendRoehrle2019_TopIdeal}
and by Amend, M\"oller and R\"ohrle \cite{AMR18_RestrAsph} on which we comment in
a separate note \cite{MR27+_Corrections}.

The study of deformations of Weyl arrangements originates in the work of Shi \cite{Shi87_AlcovesAffWeyl}, \cite{Shi87_SignTypesAffWeyl}. They are certain finite subarrangements of affine Weyl arrangements.
The investigation of the extended Shi and Catalan arrangements goes back to Edelman and Reiner \cite{ER96_FreeArrRhombicTilings},
see also \cite{Athanasiadis2000_ShiCatalanArrs}.
In \cite[Prob.~3.17.]{FalkRandell2000_HomotopyTh2}, Falk and Randell ask if Shi arrangements are $K(\pi,1)$.
Our next theorem shows that there are (extended) instances for Dynkin types $D,E,F$ for which this is not the case.
\begin{theorem}[{Theorem \ref{thm:CatShiNotKpi1}}]
	There are extended Shi and Catalan arrangements of Dynkin types $D,E,F$ which are not $K(\pi,1)$.
\end{theorem}
In contrast, Paolini and Salvetti proved that all affine Weyl arrangements are aspherical \cite{PaoliniSalvetti2021_KpiAffArtin}.

All examples of non-$K(\pi,1)$-arrangements in our theorems above are \emph{free} arrangements
in the sense of Saito \cite{Saito80_LogForms} and Terao \cite{Terao1980_FreeI}, 
thanks to work of Abe, Barakat, Cuntz, Hoge and Terao on ideal subarrangements \cite{ABCHT16_FreeIdealWeyl} and Yoshinaga \cite{Yos04_CharaktFree} establishing freeness of extended Shi and Catalan arrangements. 
In particular, they give classes of counterexamples for Saito's conjecture (cf.\ \cite[Conj.~5.18]{OrTer92_Arr})
firstly disproven by Edelman and Reiner \cite{ER1995_SaitoConjFalse}.

Finally, our study leaves us with the following open problem.
Some evidence towards a positive answer is suggested by Theorems \ref{thm:RestrDeconeInjRk3} and \ref{thm:RestKpi1Rk4}
and the fact that all other known sufficient and necessary properties for asphericity are inherited by restrictions,
including Yoshinaga's consistency by our Theorem \ref{thm:ConsistentRestr}.
\begin{problem}
\label{prob:RestrKpi1}
	Let $\Ac$ be an aspherical arrangement and $H\in \Ac$. 
	Is $\Ac^H$ aspherical as well?
\end{problem}

The paper is organized as follows.
In Section \ref{sec:prelim} we collect some basic notions and results from the theory of hyperplane arrangements
and their topology needed for our study.
Section \ref{sec:KeyLemma} presents our key technical tool, Lemma \ref{lem:RestDeconeMap}, a certain map
from the restriction to the decone of a central arrangement and its effects on fundamental groups
and homology.
Section \ref{sec:RestKpi1} presents some theorems which establish general relations
between the asphericity of an arrangement and its restrictions using the results from the previous section.
Section \ref{sec:NonKpi1} then gives proofs of our main results.
In Section \ref{sec:consistentRestr} we prove that Yoshinaga's necessary \emph{consistency} condition is compatible with restrictions, giving some further evidence towards a positive answer to Problem \ref{prob:RestrKpi1}.

\section{Preliminaries}
\label{sec:prelim}

\subsection{Arrangements of hyperplanes and their topology}
\label{ssec:ArrTop}

In the following, $\Ac$ will be an arrangement of hyperplanes in a complex vector space
$V \isom \CC^\ell$, $\ell \geq 1$.
Its complement manifold will be denoted by $M(\Ac) = V \setminus (\bigcup_{H \in \Ac}H)$.
For $H\in \Ac$ we denote by
\[
	\Ac^H := \{H\cap K\mid K \in \Ac\setminus \{H\}\}
\]
the \emph{restriction} of $\Ac$ to $H$.

All possible intersection subspaces of hyperplanes of $\Ac$ are organized into
the \emph{intersection lattice}
\[
	L(\Ac) := \{\cap_{H\in\Bc}H \mid \Bc \subseteq \Ac\},
\] 
which is a graded lattice partially ordered by reverse inclusion,
with rank function given by $\codim_V$.
The level sets we denote by $L_k(\Ac) := \{X\in L(\Ac)\mid \codim_V(X)=k\}$.
For $X \in L(\Ac)$, the \emph{localization} of $\Ac$ at $X$ is the subarrangement
\[
	\Ac_X := \{H \in \Ac \mid X \subseteq H\}.
\]
Then \emph{rank} of $\Ac$ is $\rk(\Ac) := \codim_V(\cap_{H\in\Ac}H)$.

Further, let $\alpha_H \in V^*$ be a defining linear form with $\ker(\alpha_H) = H$.
If we choose $v \in V$ with $\alpha_H(v)=1$ and set $E := H+v$
then $d_H\Ac := \{K \cap E \mid K \in \Ac\setminus \{H\}\}$ 
denotes the \emph{affine decone arrangement} in $E$ induced by $\Ac$.

Let us recall some facts about the topology of complex hyperplane arrangements. 
All the standard facts we require can be found in the book by Orlik and Terao \cite[Ch.~5]{OrTer92_Arr}.

The map $M(\Ac)\to M(d_H\Ac)\times\CC^\times$,  
$u\mapsto \left(\frac{u}{\alpha_H(u)},\,\alpha_H(u)\right)$ is a homeomorphism
with inverse $(w,t) \mapsto tw$. So $M(\Ac) \isom M(d_H\Ac)\times \CC^\times$.

For $H \in \Ac$, from its defining linear form $\alpha_H$ we get a map
\[
	\varphi_H:M(\Ac) \to \CC^\times = \CC\setminus \{0\}, v \mapsto \alpha_H(v).
\]
Let $\eta$ be the inclusion $S^1 = \{z \in \CC \mid |z|=1\} \hookrightarrow \CC^\times$ and
write $u \in H^1(\CC^\times,\ZZ)$ for the unique class with $\langle u, \eta_*[S^1]\rangle = 1$. 
Set $u_H := (\varphi_H)^*u$, the pulled back class in $H^1(M(\Ac),\ZZ)$.

The following fundamental theorem is due to Brieskorn \cite{Brieskorn1971_GroupesDeTresses},
see also \cite{OrlSol1980_CombTop}.

\begin{theorem}
	\label{thm:BrieskornOrlikSolomonCohom}
	The cohomology $H^\bullet(M(\Ac),\ZZ)$ of the complement is torsion free, generated by $1$ and $u_H$ ($H\in\Ac$).
\end{theorem}

The next theorem is an immediate consequence of the affine Lefschetz hyperplane section theorem, e.g.\ see \cite{HammLe1985_QProjLefschetz}.
\begin{theorem}
\label{thm:ZariskiLefschetzSect}
Let $\Ac$ be a central (resp.\ affine) arrangement in $V=\CC^\ell$, $\ell\geq 1$.
Further, let $L \subseteq V$ be an affine $1$-dimensional subspace, generic with respect to $\Ac$, that is $|\Ac\cap L| = |\Ac|$. 
Then for the map $i:M(\Ac)\cap L \hookrightarrow M(\Ac)$ the induced map $i_*$ on $\pi_1$ is surjective
 and in particular maps meridian generators of $\pi_1(M(\Ac)\cap L)$ to meridian generators of $\pi_1(M(\Ac))$.
\end{theorem}

The previous theorem moreover yields the following, cf.\ \cite[Sec.~2.3]{Suciu2014_MilnorFibrations}.
\begin{remark}
	\label{rem:MeridianDualCohom}
	The fundamental group $\pi_1(M(\Ac))$ is generated by meridians $m_H$ around
	the hyperplanes $H\in\Ac$, i.e.\ boundaries of small discs in $M(\Ac)$ transversal
	to $H$.
	Let $h:\pi_1(M(\Ac))\to H_1(M(\Ac),\ZZ)$ denote the Hurewicz map.
	Then the classes $h(m_H)$ form a basis of $H_1(M(\Ac),\ZZ)$ which is dual to $(u_H)_{H\in\Ac}$.
	For $H,K \in \Ac$ the defining linear form
	$\alpha_H$ restricted to a small disc transversal to the hyperplane $K$ has a simple zero at the center
	if and only if $K=H$, so its boundary has winding number $1$ under $\alpha_H$ if $K=H$ and $0$ otherwise.
	Thus
	\[
	\langle u_H,h(m_K)\rangle = \wind_0(\varphi_H\circ m_K) = \delta_{H K}.
	\]
\end{remark}

\subsection{Cohomology of arrangement groups}
\label{ssec:CohomArrGrps}

We recall some basic notions from the cohomology of groups. A standard reference for us is
Brown's book \cite{Brown1982_GroupCohom}.
For a discrete group $G$ we denote by $\cd_\ZZ(G)$ its \emph{cohomological dimension} that is
the least length of a projective resolution of $\ZZ$ as a trivial $\ZZ G$-module.

\begin{lemma}
	\label{lem:cdpi1}
	Let $\Ac$ be an arrangement of rank $\ell$ and $G = \pi_1(M(\Ac))$ its fundamental group. 
	Then $\cd_\ZZ(G)\geq \ell$.
\end{lemma}
\begin{proof}
	Let $c:M(\Ac) \to K(G,1)$ be the classifying map (cf.\ \cite[Prop.~1B.9]{Hatcher2002_AT}).
	This induces an isomorphism of $H^1(M(\Ac),\ZZ)$ and $H^1(G,\ZZ)$. 
	Since $H^\bullet(M(\Ac),\ZZ)$ is generated by $H^1(M(\Ac),\ZZ)$ by Theorem \ref{thm:BrieskornOrlikSolomonCohom},
	$c^\bullet:H^\bullet(G,\ZZ) \to H^\bullet(M(\Ac),\ZZ)$ is surjective.
	Since $H^\ell(M(\Ac),\ZZ) \neq 0$ by the Orlik-Solomon Theorem \cite{OrlSol1980_CombTop}, 
	we immediately get $H^\ell(G,\ZZ)\neq 0$.
	Thus $\cd_\ZZ(G)\geq \ell$.	
\end{proof}

\begin{corollary}
	\label{coro:Kpi1cdG}
	Let $G = \pi_1(M(\Ac))$ and $\Gamma = \pi_1(M(d_H\Ac))$.
	If $\Ac$ is an aspherical arrangement of rank $\ell$ then $\cd_\ZZ(G) = \ell$
	and $\cd_\ZZ(\Gamma) = \ell-1$.
\end{corollary}
\begin{proof}
	Since $M(d_H(\Ac))\times \CC^\times \isom M(\Ac)$ we have $G = \Gamma \times \ZZ$.
	Asphericity of $\Ac$ implies $\cd_\ZZ(G)\leq \ell$ and the statement follows from the previous lemma.
\end{proof}

This leads to the following necessary criterion, cf.\ \cite[Thm.~3.2]{FalkRandell87_HomotopyArr}.
\begin{theorem}
	\label{thm:AbelianSubgroupRkKPi1}
	Let $\Ac$ be an aspherical arrangement of rank $\ell$ and let $A\isom \ZZ^k \leq \Gamma = \pi_1(M(d_H\Ac))$ be a free abelian subgroup.
	Then $k \leq \ell-1$.
\end{theorem}

The next result gives a cohomological characterization of
rank $3$ aspherical arrangements. It is a slight strengthening of a theorem due to Randell \cite{Randell1997_CohomArrGrps}.
\begin{theorem}
	\label{thm:ArrRk3CohomKpi1}
	Let $\Ac$ be an arrangement of rank $3$ with $G =  \pi_1(M(\Ac))$.
	Then $\Ac$ is aspherical if and only if $\cd_\ZZ(G)=3$.
\end{theorem}
\begin{proof}
	Assume $\cd_\ZZ(G)=3$.
	For some $H \in \Ac$ we have $M(\Ac) \isom M(d_H\Ac) \times \CC^\times$
	and $G = \Gamma \times \ZZ$ with $\Gamma = \pi_1(d_H\Ac)$. 
	Then $\cd_\ZZ(\Gamma) = 2$ and $\Gamma$ is finitely presented as the fundamental group of some finite $2$-dimensional CW-complex.
	This implies that $\Gamma$ is of type FP, see \cite[Ch.~VIII, Sec.~6.1]{Brown1982_GroupCohom}.
	By \cite[VIII, Thm.~7.1]{Brown1982_GroupCohom}, $\Gamma$ is finitely dominated, i.e.\
	there is a finite dimensional $K(\Gamma,1)$ which is  a homotopy retract of some
	finite CW-complex, 
	and with \cite[Prop.~7.2.15]{Geoghega2008_TopMethodsGrpThy} we can then deduce
	that $G = \Gamma\times\ZZ$ is of type FL.
	Now, Randell's theorem \cite[Thm.~19]{Randell1997_CohomArrGrps} 
	asserts that this implies the asphericity of $\Ac$.
\end{proof}


\section{The restriction to decone map}
\label{sec:KeyLemma}

The next fundamental lemma will later provide us with the central tool to
investigate the $K(\pi,1)$ property of arrangements.

\begin{lemma}
	\label{lem:RestDeconeMap}
	Let $H \in \Ac$. Then there are a map
	\[
	j: M(\Ac^H) \rightarrow M(d_H\Ac)
	\]
	and meridian generating systems
	$(m_X)_{X\in\mathcal A^H}$ for $\pi_1(M(\Ac^H))$ and 
	$(\mu_K)_{K\in d_H\Ac}$ for $\pi_1(M(d_H\Ac))$
	with
	\[
		j_*(m_X)=
		\prod_{\substack{cK\cap H=X}}\mu_K
	\]
	for some particular orders of the generators $\mu_K$ in the product for each $X \in \Ac^H$.
\end{lemma}
\begin{proof}
	Choose defining linear forms $\alpha_H$ for $H$ and $\alpha_K$ for $K\in \Ac\setminus\{H\}$.
	Further let $v\in V$ with $\alpha_H(v)=1$ and $E = H+v$ the affine translate of $H$ as before.
	We define continuous maps $s:M(\Ac^H) \to \RR_{\geq 0}$ and $\lambda:M(\Ac^H) \to \RR_{\geq 1}$ by
	\[
	s(x) := \sum_{K \in \Ac\setminus\{H\}} \frac{|\alpha_K(v)|}{|\alpha_K(x)|} \quad\text{ and }\quad \lambda(x) := 1 + s(x),
	\]
	and further, a continuous map $j:M(\Ac^H) \rightarrow M(d_H\Ac)$ by
	\[
	j(x) := v + \lambda(x)x.
	\]
	Indeed, $j(x) \in M(d_H\Ac)$, since for $K \in \Ac\setminus\{H\}$, we have
	\begin{align*}
		|\lambda(x)\alpha_K(x)| 
		&=  |\alpha_K(x)| + \sum_{L \in \Ac\setminus \{K,H\}}\frac{|\alpha_L(v)|}{|\alpha_L(x)|}|\alpha_K(x)| + |\alpha_K(v)| \\
		&\geq |\alpha_K(x)| + |\alpha_K(v)| \\
		& > |\alpha_K(v)|,
	\end{align*}
	and thus $\alpha_K(j(x)) \neq 0$.
	
	It remains to prove the claim for the fundamental groups.
	For some $\epsi >0$ define $E_\epsi := H +\epsi v$
	and $M_\epsi := M(\Ac) \cap E_\epsi$ which can be identified with the decone complement by dilation.
	Let us consider the modified maps $\lambda_\epsi(x) := (1+\epsi s(x))$ and
	$j_\epsi(x) := \epsi v + \lambda_\epsi(x)x$. Then $j_\epsi(x) \in M_\epsi$ 
	which we can equivalently consider to prove the statement.
	
	Now, let $L$ be some line in $H$ which is generic with respect to $\Ac^H$ and write $p_X = X\cap L$, $X \in \Ac^H$
	for the corresponding intersection points in $L$.
	Choose small pairwise disjoint discs $D_X \subseteq L$ with center $p_X$.
	Then, for $\epsi$ small enough, 
	the translated line $L_\epsi := L + \epsi v$ is generic with respect to the dilated decone 
	since all $K\cap E_\epsi$ are parallel to $K\cap H =X$ and $L$ is transversal to $X$, thus also to $K \cap E_\epsi$.
	Moreover, for small enough $\epsilon$,  
	each translated disk $D_X + \epsi v \subseteq L_\epsi$ only contains exactly the points $q_K = L_\epsi \cap K$
	with $K \cap H = X$ in their interior.
	
	Now, choose a base point $b \in M(\Ac^H)\cap L$ and connecting paths from $b$ within $L \setminus \cup_{X \in \Ac^H}(\interior D_X)$ to each boundary circle of $D_X$ for $X\in \Ac^H$.
	This gives loops $\gamma_X$ based at $b$ whose meridian classes $m_X = [\gamma_X]$ generate $\pi_1(M(\Ac^H)\cap L)$ and by Theorem \ref{thm:ZariskiLefschetzSect} also $\pi_1(M(\Ac^H))$.
	Denote by $\Gamma = \cup_{X \in \Ac^H} \gamma_X$ their connected union. Then $\Gamma +\epsi v \subseteq M_\epsi$.
	By the compactness of $\Gamma$ we can choose $\epsi$ even small such that 
	\[
		f_t(x) := \epsi v +((1-t)\lambda_\epsi(x) + t)x \in M_\epsi,\quad t \in [0,1].
	\]
	This yields a homotopy from $j_\epsi(\Gamma)$ to $\Gamma + \epsi v$ within $M_\epsi$.
	
	Thus, choosing appropriate loops around each of the punctures $q_K \in D_X+\epsi v$, $K\cap H = X$ and connecting them
	with the boundary circle of $D_X + \epsi v$ yields again by Theorem \ref{thm:ZariskiLefschetzSect} 
	generators $\gamma_K$ $(K\in d_H\Ac)$ of $\pi_1(M_\epsi) = \pi_1(M(d_H\Ac)$ whose meridian classes $\mu_K = [\gamma_K]$ satisfy
	\[
	j_*(m_X)=
	\prod_{\substack{K\cap H=X}}\mu_K.
	\] 
\end{proof}

The following example illustrates the map $j$ for rank $2$ arrangements which 
represents the local behavior in the general case.

\begin{example}
	\label{ex:Rk2RestDeconeMap}
	\begin{figure}
	\begin{tikzpicture}[scale=0.75]
		\draw[->,gray,very thin] (-3.5,0) -- (3.5,0);
		\draw[->,gray,very thin] (0,-3.5) -- (0,3.5);
		\draw (0,0) circle [radius=0.1];
		\draw[dashed] (0,0) circle [radius=1.41];
		\draw[->] (1.41,0.0) arc [start angle=0, end angle=30, radius=1.41];
		
		\filldraw (1,1) circle [radius=0.1];
		\node at (1.2,01.2) {$z$};
		
		\node at (-2.8,3.) {$\Ac^{H_0}$};
		\node at (4,0) {$\to$};
		\node at (4,0.35) {$j$};

		\node at (1.71,0.4) {\tiny $m_0$};
	\end{tikzpicture}
	\begin{tikzpicture}[scale=0.75]
		\node at (-2.8,3.) {$d_{H_0}\Ac$};
		\draw[->,gray,very thin] (-3.5,0) -- (3.5,0);
		\draw[->,gray,very thin] (0,-3.5) -- (0,3.5);

		\filldraw (2,2) circle [radius=0.1];
		\node at (2.2,2.4) {$j(z)$};
		
		\draw[dashed] (0,0) circle [radius=2.82];
		\draw[->] (2.82,0.0) arc [start angle=0, end angle=30, radius=2.82];
		
		\draw (-0.7,-0.7) circle [radius=0.1];
		\node at (-0.5,-0.5) {$c_n$};
		\draw (1.3,1.25) circle [radius=0.1];
		\node at (1.5,1.45) {$c_1$};
		\draw (.0,1.0) circle [radius=0.1];
		\node at (0.2,1.2) {$c_2$};

		\draw[dashed] (-0.7,-0.7) circle [radius=0.5];
		\draw[->] (-0.2,-0.7) arc [start angle=0, end angle=60, radius=0.5];
		\draw[dashed] (1.3,1.25) circle [radius=0.5];
		\draw[->] (1.8,1.25) arc [start angle=0, end angle=60, radius=0.5];
		\draw[dashed] (.0,1.0) circle [radius=0.5];
		\draw[->] (.5,1.0) arc [start angle=0, end angle=60, radius=0.5];
				
		\node at (-.4,0.4) {\tiny $\mu_2$};
		\node at (1.3,0.55) {\tiny $\mu_1$};
		\node at (-0.7,-1.4) {\tiny $\mu_n$};
	\end{tikzpicture}
	\caption{The restriction to decone map $j$ for a rank $2$ arrangement.}
	\label{fig:RestDeconeRk2}
	\end{figure}
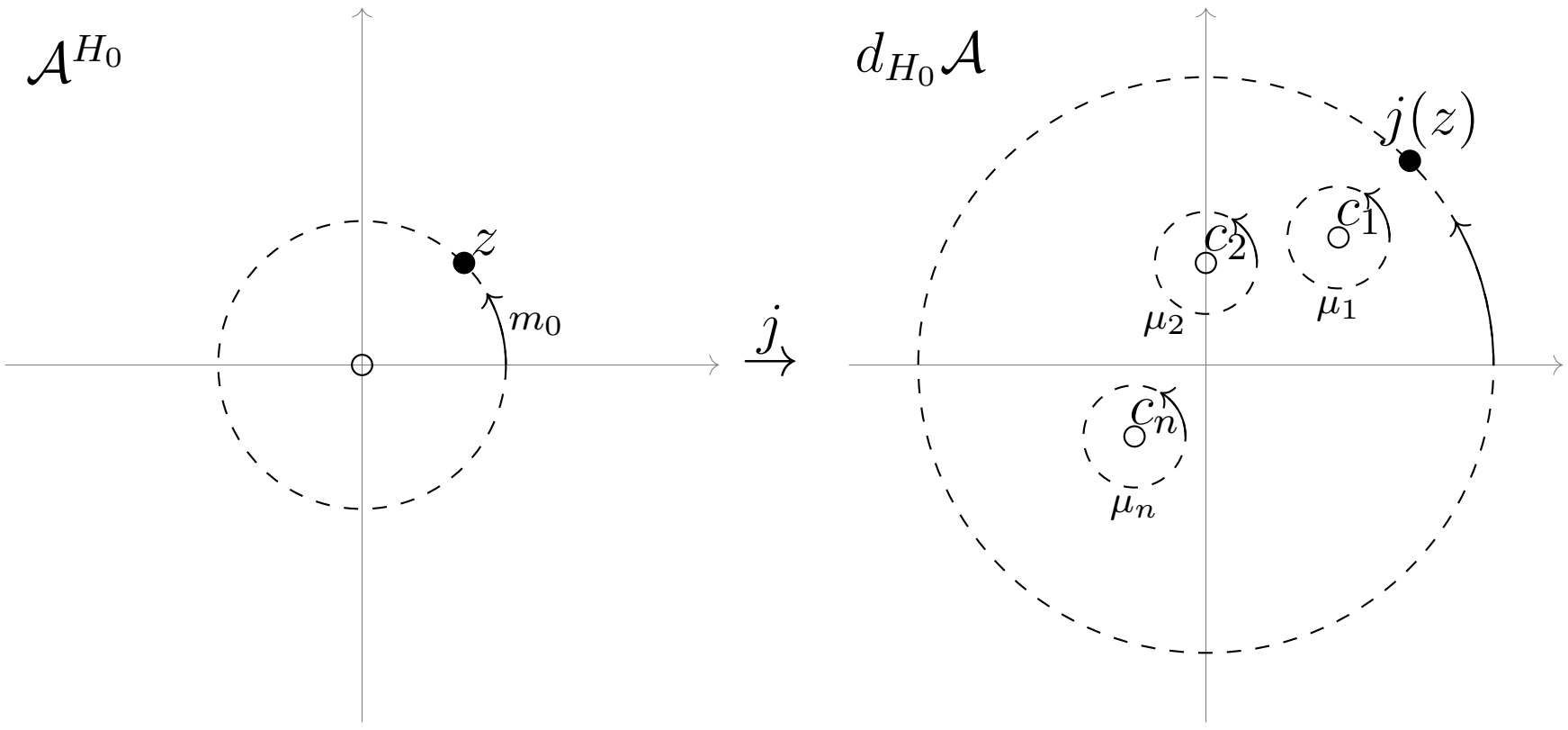
	
	Let $\Ac$ be an arrangement in $\CC^2$ with lines $H_0 = \{y=0\}$, $H_i = \{x=c_iy\}$, $c_i\in\CC$ ($i=1,\ldots,n$).
	For $v=(0,1)$ the decone arrangement $d_{H_0}\Ac = \Ac\cap (v+H_0)$
	consists of the points $c_i$ $(i=1,\ldots,n)$ in the complex plane
	and the restriction $\Ac^{H_0}$ contains as its single point the origin, 
	depicted on the right and left in Figure \ref{fig:RestDeconeRk2}.
	The map $j$ is given explicitly on these complex planes
	as $z \mapsto (1+\sum_{i=1}^n|c_i|)\frac{z}{|z|}$, i.e.\ it
	pushes the point a bit further from the origin away from all other punctures $c_i$.
	Thus, a meridian circle around the origin is mapped 
	to a bigger meridian circle around the origin
	enclosing all punctures which yields $j_*(m_0) = \prod_{i=1}^n \mu_i$ 
	in accordance with Lemma \ref{lem:RestDeconeMap}.
\end{example}
	
\begin{corollary}
\label{coro:RestHInject}
	The induced map on homology 
	\[
		H_i(j): H_i(M(\Ac^H),\ZZ) \rightarrow H_i(M(d_H\Ac),\ZZ)
	\] 
	is split injective for all $i$.
\end{corollary}
\begin{proof}
	By the previous lemma, $H_1(j)(h(m_X))=\sum_{K\cap H=X}h(\mu_K)$. 
	For the dual bases this gives $j^*u_K=u_{K\cap H}$, so $j^*$ is surjective on $H^1$.
	Since $H^\bullet(M(\mathcal A^H);\mathbb Z)$ is generated by $H^1$ by Theorem \ref{thm:BrieskornOrlikSolomonCohom}, 
	$j^*$ is surjective in every degree.
	As a surjection of finitely generated free abelian groups it splits.
	By the universal coefficient theorem (cf.\ \cite[Thm.~3.2]{Hatcher2002_AT}), $H_\bullet(j,\mathbb Z)$ is the dual map and is therefore split injective.
\end{proof}


\section{Restrictions of $K(\pi,1)$-arrangements}
\label{sec:RestKpi1}

\begin{theorem}
	\label{thm:Kpi1RestrSubgroup}
	Let $\Ac$ be an aspherical arrangement of rank $r$ and $H\in\Ac$. 
	Further let $\ZZ^k \isom A \subseteq \pi_1(M(\Ac^H))$ be a free abelian subgroup such that 
	the restricted Hurewicz map $h|_A:A \hookrightarrow \pi_1(M(\Ac^H)) \to H_1(M(\Ac^H),\ZZ)$ is injective.
	Then $k=\rk A \leq r-1$.
\end{theorem}
\begin{proof}
	Let $\Gamma = \pi_1(M(d_H\Ac))$ and $G^H = \pi_1(\Ac^H)$. 
	By the asphericity of $\Ac$ we know that $\cd_\ZZ(\Gamma) = \rk(\Ac)-1$.
 	By Corollary \ref{coro:RestHInject} and naturality of the Hurewicz map
 	we have that $H_1(j)\circ h|_A = h\circ j_*\circ(A\hookrightarrow G^H)$ is injective.
 	This shows that $j_*|_A = j_*\circ(A\hookrightarrow G^H)$ is injective, too.
 	Thus $A\isom j_*(A) \subseteq \Gamma$ which gives $k=\cd_\ZZ(A)\leq \cd_\ZZ(\Gamma) = \rk(\Ac)-1$
 	by Theorem \ref{thm:AbelianSubgroupRkKPi1}.
\end{proof}

For aspherical arrangements of rank $3$ the restriction to decone map
$j$ is always $\pi_1$-injective.
\begin{theorem}
	\label{thm:RestrDeconeInjRk3}
	Let $\Ac$ be an aspherical arrangement in $\CC^3$ and $H \in \Ac$. 
	Then the induced 
	map $j_*:\pi_1(M(\Ac^H)) \to \pi_1(M(d_H\Ac))$ of the restriction to decone map $j:M(\Ac^H)\to M(d_H\Ac)$ 
	is injective.
\end{theorem}
\begin{proof}
	Firstly, note that $\ker(j_*) \subseteq [F,F]$ where $F = F_{m-1}$ ($m=|\Ac^H|$) is the free group with $\pi_1(M(\Ac^H)) = \ZZ \times F$.
	We show $\cd_\ZZ(\im(j_*)) \leq \cd_\ZZ(\pi_1(M(d_H\Ac))) = 2$, due to Corollary \ref{coro:Kpi1cdG}, implies $N=\{1\}$.
	
	We have $\im(j_*)\isom \ZZ \times F/N$. So $\cd_\ZZ(F/N) = 1$
	and in particular 
	\[
		\frac{N\cap [F,F]}{[F,N]} = H_2(F/N,\ZZ)=0,
	\] 
	(cf.\ \cite[Ch.~II, \S 5]{Brown1982_GroupCohom}).
	So $N = [F,N]$. Let $\gamma_1F = F$ and $\gamma_{k+1}F=[F,\gamma_kF]$.
	Then $N=[F,N]$ implies $N \subseteq \gamma_{k}F$ for all $k\geq 1$,
	i.e.\ 
	\[
	N \subseteq \bigcap_{k\geq 1}\gamma_kF = \{1\},
	\]
	thanks to Magnus's Theorem (cf.\ \cite[6.1.10]{Robinson1982_GroupThy}).
\end{proof}

\begin{theorem}
\label{thm:RestKpi1Rk4}
Let $\Ac$ be an aspherical arrangement of rank $4$ and $H \in \Ac$.
If $j_*:\pi_1(M(\Ac^H))\to \pi_1(M(d_H\Ac))$ is injective then $\Ac^H$ is aspherical as well.
\end{theorem}
\begin{proof}
	Let  $\Gamma = \pi_1(M(d_H\Ac))$, $G^H = \pi_1(M(\Ac^H))$. Asphericity of $\Ac$ yields $\cd_\ZZ(\Gamma)=3$
	so $\cd_\ZZ(G^H) \leq 3$. But by Lemma \ref{lem:cdpi1} we also have $\cd_\ZZ(G^H)\geq 3$ thus
	$\cd_\ZZ(G^H) = 3$ and the statement follows with Theorem \ref{thm:ArrRk3CohomKpi1}. 
\end{proof}

For aspherical arrangements of rank $3$ we saw
in Theorem \ref{thm:RestrDeconeInjRk3} 
that $j_*$ is always injective. 
This leads to the following natural question.

\begin{problem}
	\label{prob:Kpi1_j_*injective}
	Let $\Ac$ be an aspherical arrangement and $H \in \Ac$. Is $j_*$ always injective? 
\end{problem}

A positive answer for rank $4$ would imply that restrictions
of rank $4$ aspherical arrangements are aspherical, too, thanks to Theorem \ref{thm:RestKpi1Rk4}.
This would give further strong evidence towards a positive answer to Problem \ref{prob:RestrKpi1}.


\section{(Non-)$K(\pi,1)$-arrangements}
\label{sec:NonKpi1}

We recall the useful fact that asphericity is a local property.
\begin{lemma}[{Oka's Lemma, cf.\ \cite[Lem.~1.1]{Paris1993_DeligneCpx}}]
	\label{lem:Kpi1Local}
	Let $\Ac$ be a $K(\pi,1)$-arrangement and $X \in L(\Ac)$.
	Then the localized arrangement $\Ac_X$ is aspherical as well.
\end{lemma}

\subsection{Free abelian subgroups for line arrangements}
\label{ssec:AbSubGs}

In the following, assume that $\Ac$ is an affine arrangement in $\CC^2$.
Again, we denote by $h:\pi_1(M(\Ac)) \to H_1(M(\Ac),\ZZ)$ the Hurewicz map.

The following gives a slightly more general instance of the classical simple triangle test by Falk and Randell \cite{FalkRandell87_HomotopyArr}.
\begin{lemma}
	\label{lem:CutSimpleT}
	Let $\Ac$ be an affine real line arrangement in $\RR^2$, $H_1,H_2,H_3$ lines which bound a triangle $T$ and 
	assume that $|\Ac_{H_i\cap H_j}|=2$ for $1\leq i < j \leq 3$.
	Denote by $e_i \subseteq H_i$ ($i=1,2,3$) the three edges of the triangle.
	Assume further that for all $H \in \Ac\setminus\{H_1,H_2,H_3\}$ and $p \in {H \cap \partial T}$ 
	we have that $|\Ac_p| \geq 3$ implies $p \in e_1$.
	Then there is $\ZZ^3 \isom A \leq \pi_1(M(\Ac\otimes\CC))$ with $h|_A$ injective.
\end{lemma}
\begin{proof}	
	This follows from the description of a presentation of the fundamental group
	e.g.\ given in \cite[Sec.~6.6]{CohenSuciu1997_BraidMonodromy}.
	
	After a suitable affine coordinate transformation,
	we can assume that the line $H_1$ has slope larger that any other line in $\Ac$ and that there are no vertical or horizontal lines.
	Consider the wiring diagram obtained by vertical projection, i.e.\ cutting $\RR^2$ into stripes
	with vertical lines passing through the intersection points $L_2(\Ac)$.
	Following the local rules in \cite[Sec.~6]{CohenSuciu1997_BraidMonodromy} along all intersection points on the boundary of the triangle which are by assumption either simple or such that $H_1$ is is always 
	the first and last line appearing in order,
	yields relations between meridian generators $m_{H_1}$, $m_{H_2}$ and $m_{H_3}$ 
	for the three sides of the triangle, 
	which establish their mutual commutativity and thus they generate $\ZZ^3 \isom A \leq \pi_1(M(\Ac))$.
	By Remark \ref{rem:MeridianDualCohom}, their classes are part of a basis for $H_1(M(\Ac),\ZZ)$
	and in particular $h|_A$ is injective. 
\end{proof}

\subsection{Ideal subarrangements of Weyl arrangements}
\label{ssec:WeylIdeal}

For general information about Weyl groups and their root systems, see \cite{Bourbaki2008_LieGroups4_6}.

Let $W$ be a Weyl group acting as a reflection group on the real vector space $V = \RR^\ell$.
Let $\Phi := \Phi(W) \subseteq V^*$ be a (reduced) root system for $W$ and $\Phi^+ \subseteq \Phi$ a positive system
with simple roots $\Delta \subseteq \Phi^+$.
The \emph{rank} of $W$ respectively $\Phi$ is $\rk(W) := \rk(\Phi) := \dim \RR\Phi$.
We have $\Phi^+ = (\sum_{\alpha \in \Delta} \ZZ_{\geq 0} \alpha) \cap \Phi$, i.e.\
if $\beta \in \Phi^+$ then there are integers $n_\alpha \in \ZZ_{\geq0}$ such that
$\beta = \sum_{\alpha \in \Delta} n_\alpha \alpha$.
Then the \emph{height} of $\beta$ is defined by
$$
\h(\beta) := \sum_{\alpha\in\Delta}n_\alpha.
$$

The partial order $\leq$ on $\Phi^+$ is defined by
$$
\beta \leq \gamma \, :\iff \, \gamma-\beta \in \sum_{\alpha \in \Delta} \ZZ_{\geq 0}\alpha.
$$

A subset $\Ic \subseteq \Phi^+$ is an \emph{ideal} if it is a (lower) order ideal 
in the poset $(\Phi^+,\leq)$, i.e.\ for $\alpha \in \Ic$ and $\beta \in \Phi^+$
with $\beta \leq \alpha$, we have $\beta \in \Ic$.

\begin{definition}[{\cite{SomTym2006_ExpBstableIdeals}}]
	\label{DEF_ideal}	
	If $\Ic \subseteq \Phi^+$ is an order ideal then 
	\[
	\Ac_\Ic := \{ \ker(\beta) \mid \beta \in \Ic \} \subseteq \Ac(W)
	\]
	is called an 
	\emph{ideal (sub)arrangement}.
\end{definition}

In \cite{AmendRoehrle2019_TopIdeal} Amend and R\"ohrle study
the $K(\pi,1)$-problem for ideal subarrangements.
They show that all ideal subarrangements $\Ac_\Ic$ 
of root systems $\Phi$ of type $A,B$, and $C$
are aspherical \cite[Thm.~1.4]{AmendRoehrle2019_TopIdeal}.
They conjecture \cite[Conj.~1.5]{AmendRoehrle2019_TopIdeal} that this actually holds for all Dynkin-types.

In this section, we give a proof of the following theorem showing that the conjecture is false.
\begin{theorem}
\label{thm:IdealNotKpi1}
There are ideal subarrangements of Weyl arrangements of Dynkin types $D,E,F$  which are not aspherical.
\end{theorem}

The next result gives an example of an ideal subarrangement in $D_4$
which is not aspherical.

\begin{proposition}
	\label{propo:ExIdealD4}
	Let $\Ac = \Ac_\Ic$ be the ideal arrangement corresponding to the ideal
	$\Ic \subseteq \Phi(D_4)$ of roots of height $\leq 3$
	which can be defined (coordinates w.r.t.\ simple roots) by
	\[
		Q(\Ac) = xyzw(x+y)(y+z)(y+w)(x+y+z)(x+y+w)(y+z+w).
	\]
	Then $\Ac$ is not aspherical.
\end{proposition}
\begin{proof}
	Let $H = \ker(z)$. Then $\Bc = \Ac^H$ has defining polynomial $xyw(x+y)y(x+y+w)(y+w)$
	and a picture of $d_K\Bc$ ($K={\ker(w)}$) is depicted in Figure \ref{fig:PicAID4}.
	From the picture, using Lemma \ref{lem:CutSimpleT} we can directly 
	deduce a free abelian subgroup $A' = \ZZ^3 \subseteq \pi_1(M(d_K\Bc))$
	generated by meridians around the thick lines. 
	We then obtain a free abelian subgroup $A = \ZZ^4 \subseteq \pi_1(M(\Bc))$
	with $h|_A$ injective and by Theorem \ref{thm:Kpi1RestrSubgroup}
	$\Ac$ is not $K(\pi,1)$.
	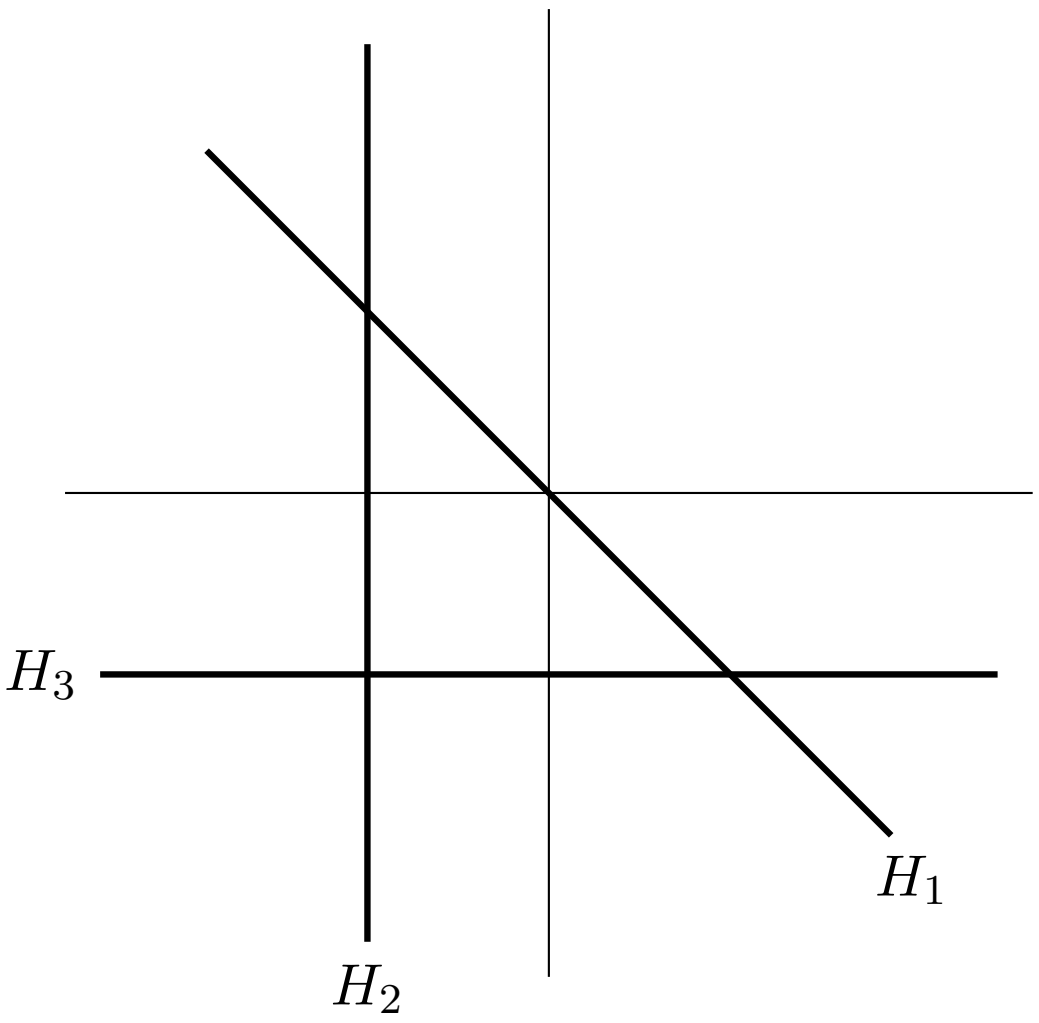
\begin{figure}
		
	\begin{tikzpicture}[scale=0.8]
		\draw (4.,0.) -- (-4.,0.);  
		\draw[very thick] (3.71,-1.5) -- (-3.71,-1.5);  
		\node at (-4.2,-1.5) {\small $H_3$}; 
		\draw (0.,4.) -- (0.,-4.);  
		\draw[very thick] (-1.5,3.71) -- (-1.5,-3.71);  
		\node at (-1.5,-4.1) {\small $H_2$}; 
		\draw[very thick] (-2.83,2.83) -- (2.83,-2.83);  
		\node at (3,-3.2) {\small $H_1$}; 
		
	\end{tikzpicture}

	\caption{The decone of a restriction of an ideal arrangement of $D_4$ with a subgroup $\ZZ^3 \cong \langle m_1,m_2,m_3\rangle$ detected by the Hurewicz map.}
	\label{fig:PicAID4}
	\end{figure}
\end{proof}

The next proposition completes the proof of Theorem \ref{thm:IdealNotKpi1}.

\begin{proposition}
	\label{propo:IdealsNotKpi1}
	There are ideal subarrangements in types $D_n (n \geq 4)$, $E_6,E_7,E_8$
	and $F_4$ which are not $K(\pi,1)$-arrangements.
\end{proposition}
\begin{proof}
	For $D_n (n \geq 4)$ and $E_6,E_7,E_8$ the statement immediately follows by localization,
	thanks to Lemma \ref{lem:Kpi1Local}, 
	since $D_4$ is a parabolic subsystem in all of these types (cf.\ \cite[Lem.~3.1]{Roe17_Ideal}). 
	
	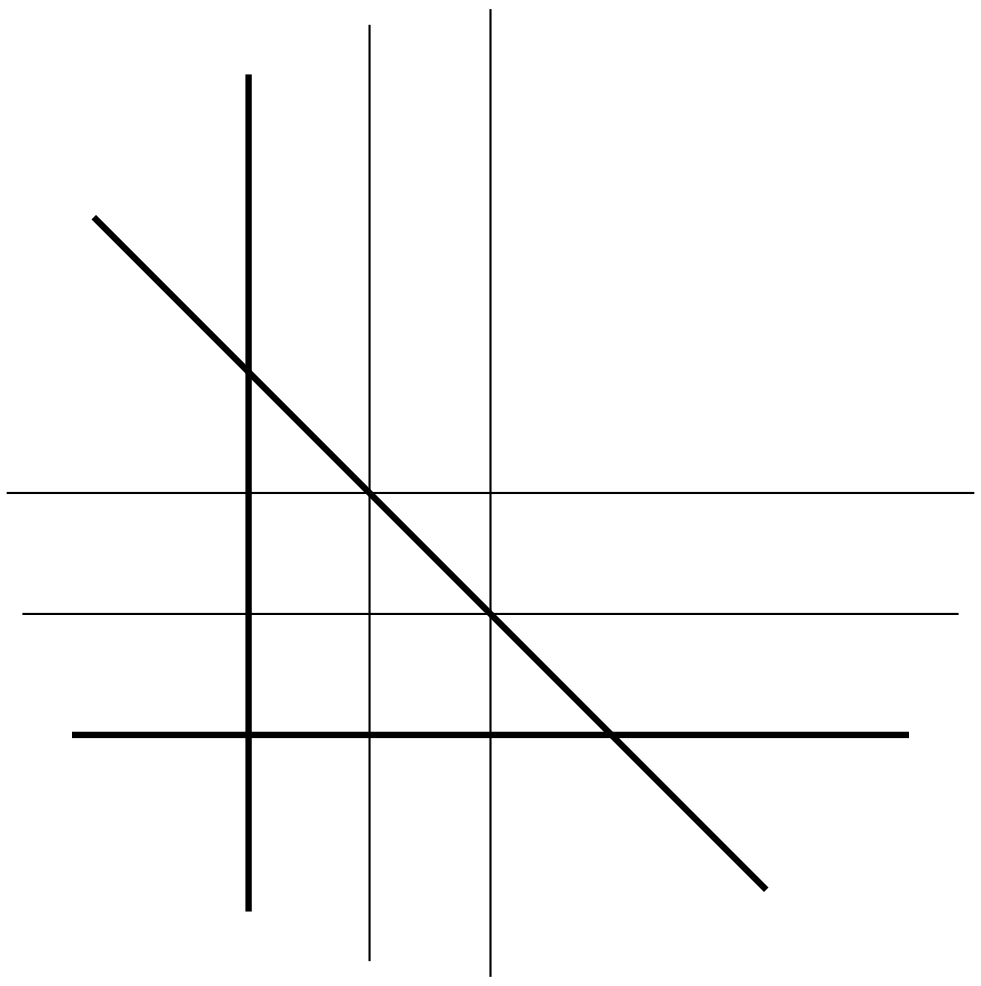
\begin{figure}
		
		\begin{tikzpicture}[scale=.8]
			\draw (4.,0.) -- (-4.,0.);  
			\draw (3.87,-1.) -- (-3.87,-1.);  
			\draw[very thick] (3.46,-2.) -- (-3.46,-2.);  
			\draw (0.,4.) -- (0.,-4.);  
			\draw (-1.,3.87) -- (-1.,-3.87);  
			\draw[very thick] (-2.,3.46) -- (-2.,-3.46);  
			\draw[very thick] (-3.28,2.28) -- (2.28,-3.28);  
		\end{tikzpicture}
		
		\caption{The decone of a restriction of $\Ac_\Ic$ with $\Ic\subseteq \Phi^+(F_4)$ 
			with a subgroup $\ZZ^3$ detected by the Hurewicz map.}
		\label{fig:PicAIF4}
	\end{figure}
	
	%
	For type $F_4$, we consider the ideal subarrangement $\Ac = \Ac_\Ic$ 
	of the ideal $\Ic$ containing all 
	roots of height $\leq 4$. This can be defined by
	\begin{align*}
		Q(\Ac) =\,\, &xyzw(x+z)(x+z+w)(x+z+2w)(x+y+z+w)\\
			&(y+w)(y+z+w)(y+z+2w)(z+w)(z+2w),
	\end{align*}
	where we take coordinates with respect to a system of simple roots.
	Then, for $H =\ker(z+w)$, the decone of the restriction 
	$\Ac^H$ is shown in Figure \ref{fig:PicAIF4}.
	A generalized simple triangle which satisfies the assumptions of Lemma \ref{lem:CutSimpleT} is drawn with thick lines.
	Thus, the statement follows with Theorem \ref{thm:Kpi1RestrSubgroup}.
\end{proof}

\subsection{Factored arrangements}
\label{ssec:Factored}

The notion of a \emph{nice} or \emph{factored} 
arrangement goes back to Terao \cite{Terao1992_Factored}.
It generalizes the concept of a supersolvable arrangement 
(cf.\  \cite[\S 2.3]{OrTer92_Arr}).

\begin{definition}
	\label{def:factored}
	Let $\pi = (\pi_1, \ldots , \pi_s)$ be a partition of $\Ac$.
	Then $\pi$ is
	\emph{nice} for $\Ac$ or a \emph{factorization} of $\Ac$  provided 
	\begin{itemize}
		\item[(i)] $\pi$ is independent, that is, 	for any choice $H_i \in \pi_i$ for $1 \le i \le s$,
		the resulting $s$ hyperplanes are linearly independent, i.e.\
		$r(H_1 \cap \ldots \cap H_s) = s$, and 
		\item[(ii)] for each $X \in L(\Ac) \setminus \{V\}$, the induced partition $\pi_X$ of $\Ac_X$
		given by the non-empty blocks of the form $\pi_i \cap \Ac_X$ admits a block which is a singleton. 
	\end{itemize}
	If $\Ac$ admits a factorization, then we also say that $\Ac$ is \emph{factored} or \emph{nice}.
\end{definition}

In \cite{Paris1995_FactoredRk3} Paris demonstrated the following
using a technique introduced by Falk in \cite{Falk1995_Kpi1Arrs}.
\begin{theorem}
	\label{thm:RealFactoredRk3Kpi1}
	Let $\Ac$ be a complexified real factored arrangement of rank $3$.
	Then $\Ac$ is aspherical.
\end{theorem}

This subsequently led Falk and Randell to ask the natural question
if this extends to higher ranks \cite[Prob.~3.12]{FalkRandell2000_HomotopyTh2}.

The next result gives a negative answer.
\begin{theorem}
	\label{thm:FactRk4NotKpi1}
	There are complexified real factored arrangement of rank $\geq 4$ which
	are not aspherical.	
\end{theorem}
\begin{proof}
	It was shown in \cite[Lem.~6.1]{Roe17_Ideal} that the ideal subarrangement
	$\Ac_\Ic$ in type $D_4$ considered in Proposition \ref{propo:IdealsNotKpi1} 
	is (inductively) factored.
	Thus, the statement follows thanks to Proposition \ref{propo:IdealsNotKpi1}.
\end{proof}

\subsection{Extended Shi and Catalan arrangements}
\label{ssec:ShiCatalan}

Let $W$, $V$ and $\Delta \subseteq \Phi^+ \subseteq \Phi \subseteq V^*$ be as in Subsection \ref{ssec:WeylIdeal}.
Embed $V \subseteq V' = \RR^{\ell+1}$ and let $z \in (V')^* \setminus \{0\}$
such that $V = \ker(z) =: H_z$, i.e.\ $z$ corresponds to the $(\ell+1)$st coordinate.
For $j \in \ZZ$ define $$H_\alpha^j := \ker(\alpha-jz).$$

The study of deformations of Weyl arrangements originates in the work of Shi \cite{Shi87_AlcovesAffWeyl}, \cite{Shi87_SignTypesAffWeyl}.
The following special instances were first studied by Edelman and Reiner in \cite{ER96_FreeArrRhombicTilings},
see also \cite{Athanasiadis2000_ShiCatalanArrs}.

\begin{definition}
	\label{Def_IdealShiCatalan}
	For $k \in \ZZ_{>0}$ the \emph{extended Shi arrangements}
	are defined as
	\[
	\Shi^k := \{ H_\alpha^j \mid -k+1\leq j \leq k \} \cup \{H_z \},
	\]
	and the \emph{extended Catalan  arrangements} are
	$$\Cat^k := \{ H_\alpha^j \mid -k\leq j \leq k \} \cup \{H_z \}.$$
\end{definition}

It turns out, that all ideal subarrangements
appear as localizations of extended Shi and Catalan arrangements for sufficiently
large $k$.
\begin{proposition}
	\label{propo:CatShiLocalIdeals}
	Let $\Ac_\Ic$ be an ideal subarrangement for some ideal $\Ic \subseteq \Phi^+$.
	Then there is a $k\geq 0$ and $X \in L(\Shi^k)$ such that $\Ac_\Ic \isom (\Shi^k)_X$.
	The same statement holds for $\Cat^k$.
\end{proposition}
\begin{proof}
	By a theorem of Shi \cite{Shi1997_SignTypes},
	there is a bijection between ideals $\Ic \subseteq \Phi^+$ 
	and certain sub-regions of the open dominant Weyl chamber
	$C := \{v \in V\mid \alpha(v)>0$ for all $\alpha \in \Phi^+\}$ 
	as follows.
	The additional translated affine hyperplanes $H_{\alpha}^1$ ($\alpha \in \Phi^+$) in $d_{H_z}\Shi^1$
	dissect $C$ into regions we denote by $\Rc$.
	The map $\Rc \to 2^{\Phi^+}, R \mapsto \Ic(R)$ 
	given by picking a point $v \in R$ and taking the subset $\Ic(R) := \{\alpha\in\Phi^+\mid \alpha(v)<1\}$
	gives a bijection from the regions of $d_{H_z}\Shi^1$ contained in $C$ with ideals $\Ic \subseteq \Phi^+$
	by \cite[Thm.~1.4]{Shi1997_SignTypes}.
	Now, pick a point $v \in C$ with rational coordinates in region $R$ with $\Ic = \Ic(R)$.
	Then there is a $q \in \ZZ_{\geq 0}$ with $q\alpha(v) = k_\alpha$ for some $k_\alpha \in \ZZ_{>0}$ ($\alpha \in \Phi^+$)
	and $\Ic = \{\alpha\mid k_\alpha < q\}$. For $\lambda := qv$ and $k := \max_{\alpha \in \Ic}\{k_\alpha\}$
	we have $\Ic := \{\alpha\mid \alpha(\lambda)\leq k\}$.
	Now, an $X \in L(\Shi^k) \subseteq L(\Cat^k)$ with $(\lambda,-1)\in X\setminus (\Shi^k)^X$
	yields $\Shi^k_X = \Cat^k_X = \{H_{\alpha,k_\alpha} \mid \alpha \in \Ic\} \isom \Ac_\Ic$.
\end{proof}

\begin{example}
	\label{ex:CatD4_I}
	Let $\Phi$ be the root system of type $D_4$ where we take coordinates in $V^*$
	with respect to a system of simple roots $\Delta \subseteq \Phi^+$.
	Then in these coordinates, for the subspace $X = \langle (1,0,1,1,-1)\rangle \in L(\Shi^2) \subseteq L(\Cat^2)$ 
	and the ideal $\Ic \subseteq \Phi^+$ consisting of all roots of height at most $3$ 
	(also considered in Proposition \ref{propo:ExIdealD4})
	we have 
	\begin{align*}
		\Shi^2_X = \Cat^2_X = \{ &( 1, 0, 0, 0, -1 )^\perp, ( 0, 1, 0, 0, 0 )^\perp, ( 0, 0, 1, 0, -1 )^\perp, 
		( 0, 0, 0, 1, -1 )^\perp, \\
			&( 1, 1, 0, 0, -1 )^\perp, ( 0, 1, 1, 0, -1 )^\perp,( 0, 1, 0, 1, -1 )^\perp, \\
			&( 1, 1, 1, 0, -2 )^\perp, ( 1, 1, 0, 1, -2 )^\perp, ( 0, 1, 1, 1, -2 )^\perp \}\\
			= \{ &H_\alpha^{k_\alpha}\mid \alpha \in \Ic\} \isom \Ac_\Ic
	\end{align*}
	for some $k_\alpha\in \ZZ$ which can be read of from the last coordinates above.
%
\end{example}

The proposition entails the following result.

\begin{theorem}
	\label{thm:CatShiNotKpi1}
	There are extended Shi and Catalan arrangements of Dynkin types $D,E,F$ which are not $K(\pi,1)$.
\end{theorem}
\begin{proof}
	Theorem \ref{thm:IdealNotKpi1} gives the existence of non-$K(\pi,1)$ ideals in types $D,E,F$.
	They appear as localizations of extended Catalan and Shi arrangements of corresponding types
	by Proposition \ref{propo:CatShiLocalIdeals} and
	Lemma \ref{lem:Kpi1Local} excludes their asphericity.
\end{proof}



\section{consistency and restrictions}
\label{sec:consistentRestr}

In this section, we demonstrate that consistency, a further necessary property for
asphericity of complexified real arrangements established by Yoshinaga in \cite{Yoshinaga2024_Consistent}
is inherited by restriction.
Since formality is implied by consistency (see \cite[Sec.3.2]{DDBP2026_ClealinessVGAlg}) this is reminiscent
of the compatibility of formality with restrictions established in \cite{MMR23_Formality}.

For this section, let $\Ac$ be an arrangement in a real vector space $V$ with a choice of defining linear forms $\alpha_H \in V^*$.
Then the chambers, i.e.\ connected components of $V \setminus \cup_{H\in\Ac}H$ correspond exactly to the set of sign vectors
\[
	\Tc(\Ac) := \{ (\sgn(\alpha_H(v)) \mid H \in \Ac) \mid v \in V\setminus \cup_{H\in\Ac}H\} \subseteq \{+,-,0\}^\Ac.
\]

\begin{definition}[{\cite[Sec.~2.2]{Yoshinaga2024_Consistent}, see also \cite{BarkleySpeyer2027_AffExtLattice}}]
\label{def:consistency}
Define 
\[
	\Tc_k(\Ac) := \{\sigma \in \{+,-\}^\Ac \mid \sigma|_{\Ac_X} \in \Tc(\Ac_X) \text{ for all }X\in L_k(\Ac)\}.
\]
We have $\Tc(\Ac) = \Tc_{\rk(\Ac)} \subseteq \Tc_{\rk(\Ac)-1}(\Ac) \subseteq \ldots \subseteq \Tc_2(\Ac) \subseteq \{+,-\}^\Ac$.
The arrangement $\Ac$ is \emph{consistent} (or \emph{clean}) if $\Tc(\Ac) = \Tc_2(\Ac)$.
\end{definition}

The following theorem due to Yoshinaga connects consistency with asphericity.
\begin{theorem}[{\cite[Thm.~5.1]{Yoshinaga2024_Consistent}}]
	\label{thm:YosKpiconsistent}
	Let $\Ac$ be a real arrangement whose complexification is aspherical. Then $\Ac$ is consistent. 
\end{theorem}

\begin{theorem}
	\label{thm:ConsistentRestr}
	Let $\Ac$ be a real arrangement and $H \in \Ac$.
	If $\Ac$ is consistent then so is $\Ac^H$.
\end{theorem}
\begin{proof}
	Let $\varphi:\Ac^H \to \Ac' = \Ac\setminus\{H\}$ be a section to the
	natural restriction map $\Ac' \to \Ac^H, H'\mapsto H\cap H'$ and for each $K \in \Ac^H$ take
	$\alpha_{\varphi(K)}|_K$ as its defining linear form.
	Let $\overline{\sigma} \in \Tc(\Ac^H)$ be a sign vector representing a chamber of $\Ac^H$.
	Then there are exactly two sign vectors $\sigma^{\pm} \in \Tc(\Ac)$ corresponding to chambers adjacent to $H$ with 
	\[
	 \sigma^\pm(H)=\pm\quad\text{ and }\quad \overline{\sigma} = \sigma^\pm\circ \varphi.
	\]
	So we get well defined injections $\psi^\pm:\Tc(\Ac^H) \to \Tc(\Ac)$ from sign vectors of chambers of $\Ac^H$ 
	to sign vectors of chambers of $\Ac$ adjacent to $H$ and on its positive and negative side.
	If $X \in L_k(\Ac)$ we either have $X \subseteq H$ and $X \in L_{k-1}(\Ac^H)$ or $X\cap H \in L_k(\Ac^H)$
	and in either case, with $Y = X\cap H$ we get maps $\psi^\pm_Y:\Tc(\Ac^H_Y) \to \Tc(\Ac_Y)$.
	These together yield maps $\psi^\pm_k:\Tc_k(\Ac^H) \to \Tc_{k}(\Ac)$ for $k\geq 1$.
	
	Now, let $\overline{\sigma}\in \Tc_2(\Ac^H)$.
	Then $\sigma^\pm = \psi_2^\pm(\overline{\sigma}) \in \Tc_2(\Ac) = \Tc(\Ac)$ by the consistency of $\Ac$.
	Take $v^\pm$ in chambers corresponding to $\sigma^\pm$ with $\sigma^\pm = (\alpha_{L}(v^\pm) \mid L\in\Ac)$.
	Then for $q = H\cap[v^{-},v^{+} ]$ the intersection point of the line segment with the hyperplane, 
	we have $(\sgn(\alpha_K(q))\mid K\in\Ac^H) = \overline{\sigma} \in \Tc(\Ac^H)$ 
	by our compatible choice of linear forms.
	So $\Tc_2(\Ac^H) = \Tc(\Ac^H)$ and $\Ac^H$ is consistent.
\end{proof}


\section*{Acknowledgment}

The author is thankful to Beno\^it Guerville-Ball\'e for discussions on presentations of fundamental groups.
He is also thankful to Gerhard R{\"o}hrle for helpful comments on a previous version of the manuscript.
The author was funded by the Deutsche Forschungsgemeinschaft (DFG, German Research Foundation), DFG Grant \#MU 5286/1-1 (project number: 539874788) to P.~M\"ucksch. 

\section*{Statement on the use of AI}
\label{sec:AI_Declaration}

The author was aware of some substantial errors in the paper by Amend and R\"ohrle \cite{AmendRoehrle2019_TopIdeal}.
During a discussion with ChatGPT-6 Astra on these issues
and consequences for the following paper \cite{AMR18_RestrAsph}, 
the model presented a preliminary version of
Lemma~\ref{lem:RestDeconeMap} together with an argument for Proposition \ref{propo:ExIdealD4}.
The proof of Lemma~\ref{lem:RestDeconeMap} presented here is due to the author.

In further discussions with the same model concerning
Problem~\ref{prob:RestrKpi1},
Theorems~\ref{thm:RestrDeconeInjRk3} and~\ref{thm:RestKpi1Rk4} were proposed,
and the refinement of Randell's result stated in
Theorem~\ref{thm:ArrRk3CohomKpi1} and used in the proof of Theorem \ref{thm:RestKpi1Rk4}.

The exposition at hand is due to the author. 
ChatGPT-6 Sol and Astra were further used to double-check some proofs developed by the author 
and to help locate references.
The author takes full responsibility for the content of this paper.


\providecommand{\etalchar}[1]{\ensuremath{^{#1}}}
\providecommand{\bysame}{\leavevmode\hbox to3em{\hrulefill}\thinspace}
\providecommand{\href}[2]{#2}
\providecommand{\url}[1]{\texttt{\detokenize{#1}}}
\providecommand{\MR}{\relax\ifhmode\unskip\space\fi MR~}
\providecommand{\MRhref}[2]{\href{https://mathscinet.ams.org/mathscinet-getitem?mr=#1}{#2}}

\end{document}